\documentclass[11pt,letterpaper]{article}
\usepackage[hmargin=0.96in,vmargin=0.88in]{geometry}
\usepackage{amsmath,amssymb,amsthm,booktabs}
\usepackage[T1]{fontenc}
\usepackage{lmodern,microtype}
\usepackage{tikz}
\usepackage[hidelinks,hyperfootnotes=false]{hyperref}
\hypersetup{pdftitle={Weighted antimagic labelings of graphs of minimum degree at least six},
pdfauthor={Kecai Deng and Xiaowei Yu},pdfkeywords={antimagic labeling, vertex weights, minimum degree}}
\newtheorem{theorem}{Theorem}[section]
\newtheorem{lemma}[theorem]{Lemma}
\newtheorem{conjecture}[theorem]{Conjecture}
\newtheorem{proposition}[theorem]{Proposition}
\numberwithin{equation}{section}
\newcommand{\F}{\mathbb F_3}
\newcommand{\Z}{\mathbb Z}
\newcommand{\R}{\mathbb R}
\newcommand{\one}{\mathbf 1}
\newcommand{\ee}{\mathbf e}
\newcommand{\dotu}{\mathbin{\dot\cup}}
\newcommand{\step}[1]{\par\medskip\noindent\textbf{#1.}\enspace}
\newcommand{\K}{\mathcal K}
\newcommand{\HH}{\mathcal H}

\allowdisplaybreaks[1]
\newcommand{\doi}[2]{\href{https://doi.org/#1}{#2}}
\newcommand{\Xo}{X^{\circ}}

\title{Weighted antimagic labelings of graphs\\of minimum degree at least six}
\author{Kecai Deng$^{1}$ and Xiaowei Yu$^{2,*}$\\[5pt]
\small $^{1}$School of Mathematical Sciences, Huaqiao University, Quanzhou 362000, Fujian, China\\
\small $^{2}$Beijing Institute of Technology, Zhuhai, Guangdong 519088, China}
\date{}
\begin{document}
\maketitle
\begingroup
\renewcommand{\thefootnote}{}
\footnotetext{\emph{Date.} January 3, 2027.\\
Kecai Deng, \texttt{kecaideng@126.com}.\\
$^*$Corresponding author\enspace Xiaowei Yu, \texttt{xwyu2013@163.com}.}
\endgroup
\begin{abstract}
We prove that every finite simple graph of minimum degree at least six is
weighted-$0$-antimagic. Given arbitrary real vertex weights, we label the $m$ edges bijectively
with $1,\ldots,m$ so that the sums of the incident labels, each increased by the weight of the
corresponding vertex, are pairwise distinct. The graph may be disconnected. We reserve three
edges at each leaf of a spanning star forest. Grouping a subset of the remaining edges into
triples lets us impose congruences at the matched leaves while requiring the labels in specified pairs to differ
modulo three. An ordered selection lemma then allows us to exchange labels in these pairs to
control the sums at the centers.


\end{abstract}

\section{Introduction}
Let $G$ be a finite simple graph with $n$ vertices and $m$ edges, and write $[r]=\{1,\ldots,r\}$
for integers $r\ge0$. For a vertex weighting $w:V(G)\to\R$ and a bijection $f:E(G)\to[m]$, put
\[
                  s_{w,f}(v)=w(v)+\sum_{e\ni v} f(e).
\]
An \emph{antimagic labeling} is a bijection $f$ for which $s_{0,f}$ is injective. Hartsfield and
Ringel~\cite{HR} proposed the following conjecture.

\begin{conjecture}[Hartsfield and Ringel]
Every connected graph on at least three vertices admits an antimagic labeling.
\end{conjecture}

Following Matamala and Zamora~\cite{MZ}, we call $G$ \emph{weighted-$0$-antimagic} if for every
$w$ there is a bijection $f$ for which $s_{w,f}$ is injective. The zero indicates that no extra
labels are allowed.

\begin{theorem}\label{thm:main}
Every finite simple graph of minimum degree at least six is weighted-$0$-antimagic.
\end{theorem}

In particular, taking $w=0$ gives an antimagic labeling. In either setting the sums must
distinguish vertices even in different components. The first version of this paper,
\href{https://arxiv.org/abs/2612.08507v1}{arXiv:2612.08507v1}, proved Theorem~\ref{thm:main}
with seven in place of six.

\subsection*{Background}
For ordinary antimagic labelings, Alon, Kaplan, Lev, Roditty and Yuster~\cite{AKLRY} proved that
minimum degree at least $C\log n$ suffices for an absolute constant $C$. Eccles~\cite{Eccles}
proved that average degree at least $4182$ suffices for graphs with no isolated edge and at most
one isolated vertex. For bipartite graphs, Deng~\cite{Deng} obtained a minimum degree bound of
fifteen. Gao and Shan~\cite[Theorem~1.4]{GS} have announced a proof of the conjecture for
connected graphs of order at least $10^{795}$.

For prescribed vertex weights, Hefetz~\cite{Hefetz} and Wong and Zhu~\cite{WZ} obtained general
bounds allowing extra labels. The formulation with positive integer weights used in~\cite{WZ} is
equivalent to the real formulation. Indeed, for any integer $c$,
\[
         s_{\lfloor w\rfloor+c,f}(v)=\lfloor s_{w,f}(v)\rfloor+c.
\]
Choosing $c$ large enough makes the new weights positive, and distinguishing the new sums
distinguishes the original sums. We therefore work with integer weights.

For the exact label set $[m]$, Matamala and Zamora~\cite{MZ} observed that the logarithmic
minimum degree bound extends to weighted sums. A constant bound follows from
Eccles~\cite[Lemma~12 and the end of Section~5]{Eccles}. In the author's preprint, the choice
$(k_1,k_2)=(13,11)$ gives minimum degree $1663$ and allows any set of $m$ integer labels
containing $[297n]$. The set $[m]$ qualifies since $2m\ge1663n$.

Let $d_0$ be the least integer for which $\delta(G)\ge d_0$ guarantees the weighted property.
Then
\[
                            3\le d_0\le6.
\]
For the lower bound, give the two parts of $K_{2,2}$ weights zero and one,
respectively~\cite{MZ}. Adjacent vertices have distinct unweighted sums, since they share one
label and have different remaining labels. If the sums within each part are also distinct, the
four sums must therefore be $3,4,6,7$ in some order, as the two sums in each part add to ten.
Adding one to either $\{3,7\}$ or $\{4,6\}$ creates a collision with the other set. We
conjecture that the lower bound is sharp.

\begin{conjecture}
Every finite simple graph of minimum degree at least three is weighted-$0$-antimagic.
\end{conjecture}

\subsection*{Proof strategy}
Cranston~\cite{Cranston} reserved a matching in the cubic bipartite case, and
Eccles~\cite[Lemmas~18--20]{Eccles} used a star forest and congruences at its leaves. Our
construction reserves a spanning star forest with one distinguished edge per star, together with
two further edges at each leaf. The distinguished edges form a matching. We aim to make the sums
at the matched leaves congruent modulo three and to keep the centers out of that residue.
Section~\ref{sec:tools} uses Hall's difference theorem and the star ordering from the first
version to finish the labeling once this separation holds. It also handles a variant with one
exceptional leaf.

Two constraints become sharp at minimum degree six. First, a leaf may have only three neighbors
among the centers. Reserving all three edges leaves no crossing edge with which to adjust its
sum. Section~\ref{sec:cut} uses a maximum cut of minimum matching number to ensure that the
coefficient columns of the leaf equations span their target space affinely.

Second, with $b$ centers and $t$ leaves, the number $m-3t$ of remaining labels can be as small
as $3b$. Lemma~\ref{lem:triples} replaces the polynomial argument of the first version. By
grouping positions into triples, we solve the congruences while giving distinct residues to the
labels in up to $b$ prescribed disjoint pairs of positions. The two positions in each prescribed
pair have identical columns, so a swap can change center sums without disturbing the congruences.

Sections~\ref{sec:degrees} and~\ref{sec:components} describe these choices by a hypergraph $J$
on the centers. A second graph $R$ records unused edges between centers. The key estimate is
\[
            |E(R)|\ \ge\ \sum_{x\in V(J)}(3-d_J(x))^+,
              \qquad a^+=\max\{a,0\}.
\]
When two edges of $R$ share a vertex and their other endpoints have degree at most two in $J$,
they can supply a new pair in $J$. Both sides then decrease by two. Sections~\ref{sec:orders}
and~\ref{sec:prefix} show how to use the remaining edges in an order that preserves the
conditions already met. Section~\ref{sec:finish} counts the prescribed pairs and completes the
proof. The appendix proves the ordered selection lemma used in Section~\ref{sec:orders}.

\section{From residues to distinct sums}\label{sec:tools}
We first give the two ordering arguments for the reserved labels. The last lemma of this section
deals with the complementary interval of labels.

\subsection{Two ordering arguments}

\begin{lemma}[M.\ Hall, Jr.~\cite{Hall}]\label{lem:hall}
Let $\Gamma$ be a finite abelian group of order $h$. Every zero-sum list of $h$ elements of
$\Gamma$ is the termwise difference of two permutations of $\Gamma$.
\end{lemma}
\begin{proof}
Represent a permutation by arrows $x\to y$ and record their differences $y-x$. It suffices to
replace any two differences by $d,g$ with the same total, preserving the multiset of the other
differences. Indeed, start with the identity and designate one zero as the running difference.
At each step replace it and an unused zero by the next prescribed difference and a new running
difference. The zero-sum condition forces the last entry. This also covers $h=1$.

Delete the two arrows. Let $a,b$ be the unused tails and $u,v$ the unused heads. Since
$a+b+d+g=u+v$, the tail needed for an arrow of difference $d$ ending at $u$ is
\[
                          x=u-d=a+b+g-v.
\]
If $x$ is unused, join it to $u$ and the other unused tail to $v$. Otherwise replace $x\to w$ by
$x\to u$. We now need the displaced difference $w-x$ and the still outstanding difference $g$,
so we replace $(u,v,d)$ by $(v,w,w-x)$ and repeat. The unused tails $a,b$ and the difference $g$
stay fixed, and the displayed identity remains valid. Before
any tail repeats, the displaced heads are distinct original heads, all different from the
initial $v$. Thus at the first repeated tail the value of $v$ would be new, contradicting
$x=a+b+g-v$. The procedure terminates. Ordering the arrows by the prescribed list gives the two
permutations.
\end{proof}

To order the edges of several stars at once, we need to insert their centers into a list of
leaves. Each insertion shifts the ranks of all later leaves. The following parity argument lets
us account for these shifts simultaneously.

\begin{lemma}[Lattice paths]\label{lem:path}
Let $k\ge1$. For $1\le j\le k$ let $\gamma_j:\Z\to\Z^k$ have steps
$d_j(s)=\gamma_j(s+1)-\gamma_j(s)$ in the standard basis, with $d_j(s)=\ee_j$ except at finitely
many $s$. Every $b\in\Z^k$ has the form $\sum_j\gamma_j(g_j)$.
\end{lemma}
\begin{proof}
Write $F(g)=\sum_j\gamma_j(g_j)$. Since $F(g)-g$ is bounded, all fibers are finite. Let $m(b)$
be the parity of the number of $g$ in the fiber of $b$ whose $k$ steps $d_j(g_j)$ are distinct.
Fix $i$. Mark $(g,j)$ if the steps other than the $j$th are precisely the basis vectors other
than $\ee_i$. At each $g$ there are zero, one or two marks. There is one exactly when all steps
are distinct. If there are two, the two marked steps are equal.

Count the marks over $F(g)=b$ modulo two. Changing variables to $g=h+\ee_j$ preserves the mark
condition, since that condition ignores the $j$th coordinate. We now count marked $(h,j)$ with
$F(h)+d_j(h_j)=b$. At $h$ with two marks both or neither contribute, and at $h$ with one mark
the marked step is $\ee_i$. Hence $m(b)=m(b-\ee_i)$. On the negative tails $F(g)=g+c$ for a
constant $c$. For $b$ with all coordinates sufficiently negative, bounded displacement forces
every preimage onto those tails, where $b-c$ is the unique preimage. Thus $m$ is identically
one.
\end{proof}

\begin{lemma}[Ordering stars]\label{lem:stars}
In a star forest with $t$ edges, specified centers and no isolated vertices, designate one edge
of each star as its \emph{anchor}. Call the leaves on the other edges \emph{ordinary}. Given
integer offsets $a_v$ at the centers and ordinary leaves, one can assign the ranks in $[t]$
bijectively to the edges so that $a_v$ plus the sum of the incident ranks is different at all
these vertices.
\end{lemma}
\begin{proof}
We may assume $t>0$. Represent an anchor by its center and each other edge by its ordinary leaf.
We order these $t$ representatives. Denote the centers by $1,\ldots,k$, and the ordinary leaves
of star $i$ by $U_i$. First place the ordinary leaves in order of nondecreasing level $a_u$,
breaking ties arbitrarily. Let $r_u$ be the rank of $u$ in this list, starting at one, and put
$b_i=a_i+\sum_{u\in U_i}r_u$.

At each integer level there is a gap before the first leaf and a gap after each leaf, or just
one gap if the level is empty. Index the gaps by the level plus the number of preceding leaves.
These indices run consecutively through $\Z$. Write $L(s)$ for the level of gap $s$, and
$n_i(s)$ for the number of leaves in $U_i$ following it. Put $n(s)=(n_i(s))_{i=1}^k$. On passing
a leaf of $U_i$, the path
$\gamma_j(s)=L(s)\ee_j-n(s)$ takes step $\ee_i$. On changing levels it takes step $\ee_j$. Only
finitely many steps pass a leaf.
Lemma~\ref{lem:path} gives gaps $g_j$ with $\sum_j\gamma_j(g_j)=b$, or equivalently
\[
                          L(g_i)=b_i+\sum_j n_i(g_j).
\]
Insert center $j$ in gap $g_j$, breaking ties arbitrarily. The right side is the offset of
center $i$ plus the final ranks of its ordinary edges. Indeed, inserting center $j$ increases
the total of these ranks by $n_i(g_j)$, even when several centers enter the same gap. The anchor
contributes the rank of its center.
Every sum under consideration is now the level of its representative plus its rank, strictly
increasing in the order.
\end{proof}

\subsection{Reserving three labels at each leaf}
Let $V(G)=X\dotu Y$, with $|X|=b$ and $|Y|=t$. We call the vertices of $X$ centers and those of
$Y$ leaves, irrespective of their degrees in $G$. At each $y\in Y$ reserve three edges to $X$,
one \emph{terminal edge} and two \emph{controls}. We require the star forest $T$ of terminal
edges to contain a matching $M$ saturating $X$. The edges of $M$ are the anchors. Let $U$ be the
set of ordinary leaves, $C$ the set of controls and $H=G-(T\cup C)$. We use
\[
 \begin{array}{c|cccc}
       &T&\text{positive control}&\text{negative control}&H\\ \hline
 \text{labels}&3k&3i-2&3j-1&I=\{3t+1,\ldots,m\}
 \end{array}
\]
where $i,j,k$ each run through $[t]$. Thus the three residues at a leaf are $0,1,-1$ in $\F$.
The \emph{residue of a vertex} is its weighted sum modulo three. It is determined as soon as $H$
is labeled and the signs of the controls are fixed.

\begin{lemma}[Completion]\label{lem:finish}
Suppose $H$ has been labeled bijectively with $I$ and the controls at each leaf have been
assigned opposite signs. If every matched leaf has residue $\alpha$ and every center avoids
$\alpha$, the reserved labels can be assigned so that all weighted sums are distinct. When $T=M$
is a perfect matching, one leaf $y_*$ on an edge $py_*$ may instead have residue $\beta$,
provided all centers still avoid $\alpha$ and $p$ also avoids $\beta$.
\end{lemma}
\begin{proof}
Write the weight at $y$ plus its incident labels in $H$ as $3a_y+\rho_y$, $0\le\rho_y<3$. Its
final sum satisfies
\[
             \left\lfloor s_{w,f}(y)/3\right\rfloor=a_y+i_y+j_y-1+k_y.
\]
In $\Z/(t+1)\Z$ append $\sum_y a_y$ to the list $(-a_y)_{y\in Y}$. Apply Lemma~\ref{lem:hall}
and negate the second permutation to get a sum of two permutations. Subtract the last term of
each permutation from every term of that permutation, then drop the final zeros. The nonzero
representatives give permutations $(i_y)$ and $(j_y)$ of $[t]$ such that $a_y+i_y+j_y-1$ is
congruent to $-1-\sum_{y}a_y$ modulo $t+1$. Consequently the quotients are pairwise distinct
modulo $t+1$ for
\emph{every} permutation $(k_y)$.

Let $\sigma(v)$ be the weight plus the sum of all nonterminal labels at $v$. In the ordinary
case apply Lemma~\ref{lem:stars} with offsets $\lfloor\sigma(v)/3\rfloor$ to assign the terminal
indices. The final quotients now distinguish all centers and ordinary leaves from one another.
Residues separate centers from matched leaves.

It remains to handle the exceptional case with $\beta\ne\alpha$. Put
$\Delta=\sigma(y_*)-\sigma(p)$. Since $p$ and $y_*$ share a terminal edge,
$s_{w,f}(y_*)-s_{w,f}(p)=\Delta$. Order the centers by nondecreasing
\[
                \sigma'(x)=\sigma(x)-\Delta\,\one_{\{\sigma(x)\equiv\beta\ (\mathrm{mod}\ 3)\}}.
\]
Break ties arbitrarily and give the matching edges the labels $3,6,\ldots,3t$ in this order. The
adjusted final sums strictly increase. Centers of the same residue have the same adjustment, so
their actual sums differ. If a center of residue $\beta$ had the same sum as $y_*$, its adjusted
sum would equal $s_{w,f}(y_*)-\Delta=s_{w,f}(p)$. This is the adjusted sum at $p$, a different
center. All other comparisons follow from the residues and the leaf quotients.
\end{proof}

\subsection{Permuting labels modulo three}
The next lemma lets us reserve exchanges while imposing linear equations. The two positions of
each prescribed pair have the same coefficient, so exchanging their labels preserves the
equations.

\begin{lemma}[Grouping into triples]\label{lem:triples}
Let $b\ge1$ and $N\ge3b$. Suppose that $g_1,\ldots,g_N$ affinely span a vector space $W$ over
$\F$
with $\dim W\le b-1$. Prescribe at most $b$ disjoint pairs of positions, with equal vectors in
each pair. For every $z\in W$ and every interval of $N$ consecutive integers there is an
ordering $\ell_1,\ldots,\ell_N$ of that interval such that
\[
                          \sum_{i=1}^N\ell_i g_i=z
\]
and the two labels in each prescribed pair differ modulo three.
\end{lemma}
\begin{proof}
Keep $3b$ positions containing the prescribed pairs and an affine basis. This is possible since
the basis has at most $b$ members. Fill the other positions with the largest labels and subtract
their contribution from $z$. Partition the retained positions into $b$ triples, keeping each
prescribed pair together. In each triple at least one position is free, meaning that it belongs
to no prescribed pair. Choose the partition to maximize the dimension of the span $V$ of the
triple sums $S_1,\ldots,S_b$ of the vectors. Such partitions exist, since $p\le b$ prescribed
pairs can first be put in separate triples, leaving $3b-2p\ge p$ free positions to complete
them.

Suppose $V\ne W$. Then $\dim V\le b-2$, so the space of relations has dimension at least two. In
particular there is a relation $\sum_i\lambda_i S_i=0$ with the $\lambda_i$ not all equal. For
$\lambda_i\ne\lambda_j$, interchange arbitrary free positions of triples $i$ and $j$. The two
sums change by $d$ and $-d$, where $d$ is the incoming vector minus the outgoing vector in
triple $i$. The same linear combination now gives $(\lambda_i-\lambda_j)d$. Thus the
new span contains $d$ and consequently all the old sums. Maximality implies $d\in V$. Comparing
through a triple with a different coefficient when necessary, all free vectors have the same
image $c$ in $W/V$. A prescribed pair with common image $v$ satisfies $2v+c=0$, hence $v=c$.
Thus every retained vector has the same image in $W/V$, contradicting the presence of an affine
basis.

We have $V=W$. Assign the three residues once each in every triple. Adding $h$ to all three
residues in triple $i$ changes the required sum by $hS_i$, without changing the residue counts.
Independent translations give the desired target. Each residue occurs exactly $b$ times among
the remaining labels, so the residues can be replaced by the actual integers.
\end{proof}

\section{Choosing the cut and solving the leaf equations}\label{sec:cut}
Fix a nonempty graph $G$ with $\delta(G)\ge6$. For a partition $V(G)=X\dotu Y$ write $B=G[X,Y]$
for the spanning graph of crossing edges and put $d_v=d_B(v)$. We seek $d_y\ge3$ for all $y\in
Y$ and a matching $M$ in $B$ saturating $X$. As before, put $b=|X|$, $t=|Y|$ and $U=Y\setminus
V(M)$. Under these conditions $t\ge b$, so $Y\ne\varnothing$ and $b\ge3$. For every reservation,
\begin{equation}\label{eq:avail}
                   |E(H)|=|I|=m-3t\ge3(n-t)=3b.
\end{equation}
A leaf $y$ is \emph{tight} if $d_y=3$. Write $D$ for the set of tight leaves. These are
precisely the leaves with no crossing edge in $H$.

\subsection{Matching the centers}
Following the maximum cut argument of Shan~\cite[Section~4]{Shan}, take a maximum cut $(P,Q)$
and let $F$ be its crossing graph. Among all maximum cuts, choose one for which the matching
number $b$ of $F$ is smallest. Let $X$ be a minimum vertex cover of $F$ and put $Y=V(G)\setminus
X$.

We recall why $|X|=b$ by K\H{o}nig's theorem. Given a maximum matching, start at the unmatched
vertices in $P$ and traverse nonmatching edges from $P$ and matching edges from $Q$. No
unmatched vertex in $Q$ is reached, since that would give an augmenting path. The unreached
vertices of $P$ and the reached vertices of $Q$ form a cover containing exactly one endpoint of
each matching edge and no other vertices. Every cover has at least $b$ vertices.

The cuts $(P,Q)$ and $(X,Y)$ need not coincide. Since all $F$-neighbors of a leaf lie in $X$,
and moving one vertex cannot enlarge a maximum cut,
\[
              d_y\ge d_F(y)\ge\lceil d_G(y)/2\rceil\ge3.
\]
In particular, every tight leaf has degree six in $G$, with three neighbors in $Y$ on its own
side of $(P,Q)$.

\begin{lemma}\label{lem:cover}
Every independent set in $G[D]$ has size at most $n-2b$. There is a matching in $F[X,Y]$
saturating $X$ that misses at least one vertex of every component of $G[Y]$ contained in $D$.
\end{lemma}
\begin{proof}
Moving any independent set of tight leaves in $P$ to $Q$ preserves the size of the cut, since
each moved vertex loses and gains three crossing edges. The new matching number is at least $b$,
so at most $|P|-b$ vertices were moved. Adding the analogous bound for $Q$ proves the first
assertion.

Each component $L$ in the statement lies on one side of $(P,Q)$. Augment $F$ by adding, for each
such $L$, a vertex $a_L$ on the opposite side adjacent to all vertices of $L$. Write $A$ for the
set of added vertices. We claim that $X\cup A$ is a minimum cover of this augmented bipartite
graph.

Let $Z$ be any cover. For each $L$, delete $a_L$ from $Z$ if it belongs to $Z$. Otherwise
$V(L)\subseteq Z$. In this case delete one vertex $u_L$ of $L$ from $Z$ and move $u_L$ across
the original cut. The moved vertices are independent, so the cut remains maximum. Every old
crossing edge incident with a moved vertex has ceased to cross, and every new crossing edge
meets $V(L)\setminus\{u_L\}$ for the corresponding $L$. The remaining $|Z|-|A|$ vertices thus
cover the new cut, whose matching number is at least $b$. This proves the claim.

By K\H{o}nig's theorem the augmented graph has a matching of size $b+|A|$. Each edge of this
matching meets $X\cup A$ exactly once, and every vertex of the cover is matched. Discarding the
edges at $A$ gives the desired matching.
\end{proof}

\subsection{Improving the crossing degrees}\label{sub:changes}
Start with the matching of Lemma~\ref{lem:cover}. Maintain $d_y\ge3$ on $Y$, a matching
saturating $X$, and the condition
\begin{equation}\label{eq:tight}
 \text{every component of $G[Y]$ contained in $D$ meets $U$.}
\end{equation}
Stop if $X$ is independent. Otherwise, for a center $x$ with $d_x\le3$, make either of the
following changes whenever possible.

\step{No tight neighbor}
Move $x$ to $Y$ and delete its matching edge. The new leaf $x$ has at least three neighbors left
in $X$. Every leaf losing a crossing edge had at least four and now belongs to the component of
the unmatched leaf $x$.

\step{A unique tight neighbor $y$ that is unmatched or matched to $x$}
Interchange $x$ and $y$ and replace the old matching edge at $x$ by $yx$. The new leaf $x$ has $d_G(x)-d_x+1\ge4$ crossing edges. All leaves other than $y$ adjacent to $x$ had at least four crossing edges. Any old leaf losing a crossing edge joins the component of $x$.
Each piece left by deleting $y$ from its old leaf component either joins $x$ or contains a
former neighbor of $y$ that gains a crossing edge without losing one. Thus~\eqref{eq:tight}
persists. The edge $xy$ still crosses, so the number of crossing edges increases by
\[
                   d_G(x)-2d_x+d_G(y)-2d_y+2\ge2.
\]

The pair $(|X|,-|E(B)|)$ decreases lexicographically, so the procedure terminates. Use the final
values of $X,Y,B,M,b,t,D,U$ from now on. Every center has $d_x\ge2$, and
\begin{equation}\label{eq:forced}
 d_x\le3\quad\Longrightarrow\quad
 \text{$x$ has a nonmatching edge to a tight leaf.}
\end{equation}
Indeed, if $X$ is independent then $d_x\ge6$. Otherwise a unique tight neighbor of such an $x$
must be matched to a different center. A center with just one crossing edge would have to use it
in $M$. If there are at least two tight neighbors, at most one is matched to $x$.

\subsection{Affine spanning}
We single out one case. If $G=B$, $M$ is perfect and $3\mid b$, designate a center $p$ and write
$py_*\in M$. Call this the \emph{exceptional case}. Put $\Xo=X\setminus\{p\}$ in this case and
$\Xo=X$ otherwise. If $p$ exists, we require both controls at every leaf to avoid $p$. We refer
to the crossing edges at a leaf as its \emph{row}.

\begin{lemma}[Leaf equations]\label{lem:leaf}
After a possible change of $M$ when $X$ is independent, the following holds for every choice of
the three reserved edges per leaf respecting $M$ and the restriction at $p$. Prescribe at most
$b$ disjoint pairs of edges of $H$, each pair lying in one row or in $G[X]$, and all avoiding
$p$ if it exists. There is a bijection from $E(H)$ to $I$ that gives different residues to the
two labels of each prescribed pair and gives all matched leaves a common residue $\alpha$, with
the following exception. If $p$ was designated, $y_*$ may have another residue $\beta$, and $p$
avoids both $\alpha$ and $\beta$.
\end{lemma}

\begin{proof}
First suppose that no center was designated. Index the coordinates of $\F^b$ by the matched
leaves and put $W=\F^b/\langle\one\rangle$, where $\one$ is the all-ones vector. For $e\in E(H)$
let $g_e$ be the image in $W$ of its incidence column on the matched leaves. The reserved
residues sum to zero at each leaf. Thus the required equation is
\begin{equation}\label{eq:target}
             \sum_{e\in E(H)} f(e)g_e=-[w|_{Y\setminus U}].
\end{equation}
The columns of each prescribed pair agree. By~\eqref{eq:avail}, Lemma~\ref{lem:triples}
solves~\eqref{eq:target} once we prove affine spanning.

The columns fail to span $W$ affinely precisely when a nonzero linear functional on $W$ is
constant on them. Indeed, such a functional annihilates the span of the column differences, and
conversely a proper subspace admits a nonzero annihilator. A functional on the quotient lifts to
a vector of coordinate sum zero on the matched leaves. Extending by zero on $X\cup U$, we obtain
the obstruction
\begin{equation}\label{eq:aff}
     a\ne0,\quad a|_{X\cup U}=0,\quad \sum_v a_v=0,\quad
     a_u+a_v=c\quad(uv\in E(H))
\end{equation}
for some $c\in\F$. Its existence is independent of the reservations for a fixed matching.
Indeed, the edges within $X$ and within $Y$ are always in $H$, and the crossing edges in $H$
impose exactly $a_y=c$ at each nontight leaf and no condition at a tight leaf.

Every component of $H$ meets $X\cup U$. Indeed, a component disjoint from $X$ is a
component of $G[Y]$ consisting entirely of tight leaves, so~\eqref{eq:tight} applies. Thus $c=0$ forces $a=0$ by
propagation from a zero in each component.

An edge of $G[X]$ forces $c=0$. If $X$ became independent during the changes in
Section~\ref{sub:changes}, the last change moved a center $x$ to $Y$, since an interchanged
tight leaf would retain two neighbors in the new center set. Now $x$ and its former matched leaf
are adjacent members of $U$, again forcing $c=0$.

It remains to consider an initially independent $X$. Suppose there is an
obstruction~\eqref{eq:aff} and normalize $c=1$. Propagation from zeros gives only zeros and
ones. The zero leaves form an independent set of tight leaves containing $U$. By
Lemma~\ref{lem:cover} this set is exactly $U$, since $|U|=n-2b$. If $U=\varnothing$, all leaves
have value one, so $G=B$ and $M$ is perfect. The zero coordinate sum gives $3\mid b$, contrary
to the case assumption.

Choose $u\in U$ and a neighbor $x\in X$, and replace the matching edge $xy$ by $xu$. Each
all-tight component of $G[Y]$ was bipartite under the zero-one assignment, with minimum degree
three, and hence contained at least three zero leaves. It still meets
$U'=(U\setminus\{u\})\cup\{y\}$. Any obstruction for \emph{any} reservation with this new
matching would therefore force $U'$ to be an independent set of tight leaves by the same
argument. In particular $y$ would be tight. In the old assignment it had value one, so its three
neighbors in $Y$ belonged to $U$, and at least two still belong to $U'$. This contradicts
independence. Since $X$ is independent, the
change of matching does not affect~\eqref{eq:forced}.

\step{The exceptional case}
Now $t=b$ and $T=M$. Every edge of $H$ meets $Y$ once. Hence the sum of the leaf residues is
fixed, whereas $b$ equal residues would sum to zero. We allow one exception and control the
center matched to it. In $\F$ put
\[
      q=\sum_{\ell\in I}\ell+\sum_{y\in Y}w(y),
      \qquad z_v=w(v)+\sum_{\substack{e\in E(H)\\ e\ni v}}f(e).
\]
Choose $c\in\F\setminus\{0,q\}$ and impose the $b-1$ equations
\[
                    z_y-z_p=-c\qquad(y\in Y\setminus\{y_*\}).
\]
Each row has at least six positions, so after the three reservations it still has at least two
edges to $\Xo$. These edges alone supply all the standard basis columns of $\F^{b-1}$ and the
zero column from row $y_*$. An edge $yp$ of $H$ contributes $\ee_y-\one$, since $py_*$ is
reserved. All prescribed pairs avoid $p$ and have equal columns. Thus Lemma~\ref{lem:triples}
applies.

Set $\alpha=z_p-c$ and $\beta=\alpha+q$. Since $3\mid b$ and $\sum_{y\in Y}z_y=q$, we obtain
\[
 z_y=\alpha\quad(y\ne y_*,\ y\in Y),\qquad
 z_{y_*}=\beta,\qquad z_p=\alpha+c.
\]
The reserved edges contribute zero at $p$, which therefore avoids both $\alpha$ and $\beta$,
even if they coincide.
\end{proof}

\section{Exchanges at the centers}\label{sec:degrees}
We now fix the partition and matching of Lemma~\ref{lem:leaf}. We must make every center in
$\Xo$ avoid the residue $\alpha$, which will be known only after $H$ is labeled. We first
describe the choices available to us and then show how to distribute them among the centers.

\subsection{Pairs and triples of positions}
A pair of distinct residues in $\F$ can be written uniquely as $\{\gamma+1,\gamma-1\}$. After
crediting the mean $\gamma$ to both endpoints, we may assign $+1,-1$ in either order. We call
this choice a \emph{signing} of the pair. A triple will allow any permutation of the three
residues $0,1,-1$.

In each row set aside the matching position if present, and exclude any other position at $p$ if
it exists. In a matched row group the remaining positions into pairs, omitting one position if
their number is odd. There is at least one pair. In an unmatched row use every position, making
pairs if its size is even and one triple and pairs if its size is odd. Call the positions in
these pairs and triples \emph{selected}. Each pair or triple gives an edge on the corresponding
centers of $\Xo$. These edges form a hypergraph $J$. Parallel edges are allowed, but the
vertices within an edge are distinct since $G$ is simple.

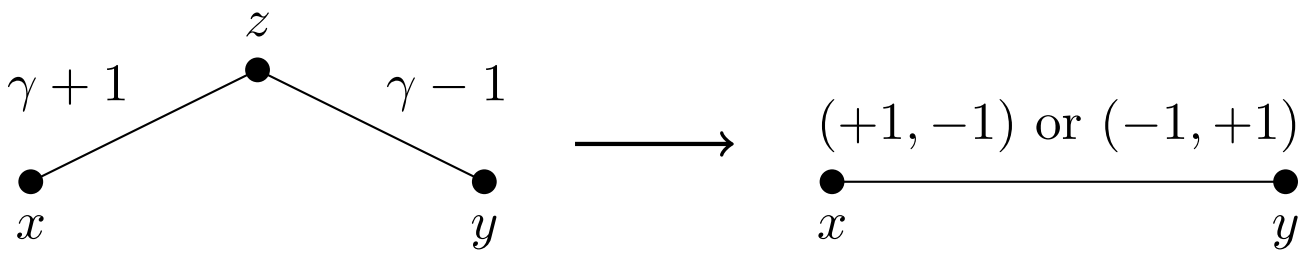
\begin{figure}[!ht]
\centering
\begin{tikzpicture}[x=1cm,y=1cm,pt/.style={circle,fill=black,inner sep=1.65pt},every node/.style={font=\small}]
\draw (-4,0) -- (-2.5,.74) node[midway,above left=-1pt] {$\gamma+1$} -- (-1,0) node[midway,above right=-1pt] {$\gamma-1$};
\node[pt,label=below:$x$] at (-4,0) {};
\node[pt,label=above:$z$] at (-2.5,.74) {};
\node[pt,label=below:$y$] at (-1,0) {};
\draw[->,thick] (-.4,.25) -- (.65,.25);
\draw (1.3,0) -- (4.3,0);
\node[pt,label=below:$x$] at (1.3,0) {};
\node[pt,label=below:$y$] at (4.3,0) {};
\node[above] at (2.8,.06) {$ (+1,-1)\ \text{or}\ (-1,+1)$};
\end{tikzpicture}
\caption{Two edges of $R$ give one pair in $J$. The contribution at $z$ is always $2\gamma$.}
\label{fig:transfer}
\end{figure}

Let $R$ initially be $G[X]$. We may remove two edges $zx,zy$ of $R$ and add a pair $xy$ to $J$,
as in Figure~\ref{fig:transfer}. We call this a \emph{transfer}. The two edges stay in $H$. If
their residues differ, interchanging their labels realizes a signing at $x,y$ while leaving the
sum at $z$ fixed. All edges of $R$ have their endpoints in $\Xo$, since $R$ is empty when $p$
exists.

We \emph{retain} an edge of $J$ if we require all its choices to remain available after solving
the leaf equations. We may also request exchanges on disjoint pairs of edges still in $R$,
without requiring a common endpoint. The next lemma counts the prescriptions needed in
Lemma~\ref{lem:leaf}.

\begin{lemma}[Realizing the exchanges]\label{lem:realize}
Count one prescription for each retained pair of $J$ and each requested pair of edges of $R$.
Retained triples require none. In each matched row deduct one if it contains a retained pair. In
each unmatched even row deduct the number of retained pairs there, up to two. If the resulting
count is at most $b$, we can satisfy Lemma~\ref{lem:leaf} and realize all retained choices and
requested exchanges independently. Here independence refers to choices of orders, which may
affect common vertices.
\end{lemma}
\begin{proof}
In a matched row take the matching edge as terminal and one pair as the controls, choosing a
retained pair if possible. The controls admit both signings. In an unmatched odd row use the
triple for the terminal edge and the controls, allowing all six orders.

In an unmatched even row choose two pairs $P,Q$, including as many retained pairs as possible.
Leave one position of $P$ provisionally in $H$ and reserve the other three positions. Once the
label from $I$ has residue $a$, keep that label in $P$ and put the reserved role of residue $a$
in $Q$. Assign one of the two remaining roles to each pair. Both pairs now have distinct
residues, and their orders can be chosen independently. Swapping in $P$ moves the actual label
from $I$ along with its position in $H$. This row is unmatched, so both positions have zero
column in~\eqref{eq:target}.

For every other retained row pair prescribe distinct residues on its two positions in $H$. For
each retained pair arising from a transfer, make the same prescription on the two edges removed
from $R$. Finally prescribe distinct residues on each requested pair still in $R$. All these
pairs are disjoint and satisfy Lemma~\ref{lem:leaf}. Once that lemma has been applied, none of
the allowed exchanges changes a matched-leaf residue or the residue at the designated center.
The terminal edges at unmatched leaves may change, but the star forest always contains $M$.
\end{proof}

\subsection{Choosing the omissions}
Regard the crossing edges as entries of an array with rows indexed by leaves and columns by
centers. We use the following form of rounding. Given entries in $[0,1]$ with integral row sums,
we may round them to zeros and ones preserving the row sums and rounding each column sum to its
floor or ceiling. Moreover, for any fixed set $Q$ of columns we may require that the sum over
$Q$ does not decrease.

To see this, add a dummy row bringing each column sum to its ceiling. Its row sum is integral.
The bipartite graph of fractional entries has no vertex of degree one, so if nonempty it
contains an even cycle. Vary the entries alternately by $+\epsilon$ and $-\epsilon$ along the
cycle. Choose the direction in which the sum over $Q$ in the \emph{original rows} does not
decrease, and continue until an entry becomes integral. All augmented row and column sums are
preserved. After finitely many steps delete the dummy row. Its final entries are zero or one,
and an initially integral entry never changes. This proves both assertions.

For $x\in\Xo$ write
\begin{equation}\label{eq:notation}
 \begin{gathered}
      j_x=d_J(x),\qquad h_x=d_R(x),\qquad k_x=(3-j_x)^+,\\
      r=|E(R)|,\qquad K=\sum_{x\in\Xo}k_x,\qquad s=r-K.
 \end{gathered}
\end{equation}
Each incident pair or triple contributes one to $j_x$. These quantities are updated after each
transfer. The crossing degrees $d_x$ remain fixed. Our aim is to keep $r\ge K$, even when some
centers have only one or two selected positions.

\begin{lemma}[Initial degrees]\label{lem:slack}
Before any transfers, the omissions can be chosen so that $s\ge0$ and every $j_x\ge1$. If
$j_x=1$, then $h_x\ge3$ and the unique selected position at $x$ lies in a tight row. If $j_x=2$,
then $h_x\ge1$. Moreover,
\begin{itemize}
\item if $s=0$, then $h_x=2k_x$ for every $x\in\Xo$,
\item if $s=1$, at most two vertices with $j_x=1$ have odd $h_x$.
\end{itemize}
\end{lemma}
\begin{proof}
Distribute each omission uniformly over the eligible positions of its row. Use zero for ineligible positions
and one for positions selected without an omission. In a row with an omission each of the
$k\ge3$ eligible positions has weight $1-1/k\ge2/3$. Thus all row sums are integral. Let $\lambda_x$ be the fractional column sum. If $X$ is independent,
each column in $\Xo$ has at least five eligible positions. Rounding gives $j_x\ge3$ and $r=K=0$,
as required.

Otherwise $\Xo=X$. At $x$ with $d_x\le3$, a nonmatching position in a tight row is forced
by~\eqref{eq:forced}. Thus every rounding as above satisfies
\[
\begin{array}{c|ccccc}
d_x & 2&3&4&5&\ge6\\ \hline
\text{lower bound on }\lambda_x&1&5/3&2&8/3&10/3\\
\text{lower bound on }j_x&1&1&2&2&3
\end{array}
\]
Since $h_x\ge6-d_x$, this proves the local assertions.

Only $(d_x,j_x)=(3,1)$ and $(5,2)$ can give $(6-d_x)^+-2k_x<0$. For $d_x\in\{3,5\}$ put
$\ell_x=(d_x-1)/2$ and take
\[
     Q=\{x:d_x\in\{3,5\},\ \lambda_x<\ell_x+1\}.
\]
Round without decreasing the sum over $Q$. In $Q$ we have $\lambda_x\ge \ell_x+2/3$ and
$j_x\in\{\ell_x,\ell_x+1\}$. If $D_-$ and $D_+$ count the lower and upper choices in $Q$,
respectively, then
\[
 D_+=\sum_{x\in Q}(j_x-\ell_x)
       \ge\sum_{x\in Q}(\lambda_x-\ell_x)
       \ge\tfrac23 |Q|,\qquad D_+\ge2D_- .
\]
The lower choices contribute $-1$ each to $(6-d_x)^+-2k_x$, the upper choices contribute $1$
each, and all contributions outside $Q$ are nonnegative. In particular a column of crossing
degree three or five outside $Q$ cannot round below $\ell_x+1$.

Put $E=\sum_{x\in X}(h_x-(6-d_x)^+)\ge0$. The degree sum in $R$ gives
\begin{equation}\label{eq:slack}
       2s=\sum_{x\in X}(h_x-2k_x)\ge E+D_+-D_-\ge E+D_- .
\end{equation}
If $s=0$, then~\eqref{eq:slack} gives $D_-=0$ and every summand $h_x-2k_x$ is nonnegative, hence zero. If $j_x=1$ and
$h_x$ is odd, then either $d_x=3$ and $x$ is counted by $D_-$, or $d_x=2$ and $x$ contributes at
least one to $E$. The last assertion follows.
\end{proof}

\subsection{Transfers and regrouping}\label{sub:regroup}
Call a vertex \emph{active} if $j_x\le2$. When both endpoints $x,y$ of a path $xzy$ in $R$ are
active, a transfer at $z$ decreases both $r$ and $K$ by two. Thus $s$ remains fixed, and the
active set can only shrink.

Apply the following rules as long as possible. In every rule $z$ must have at least two active
neighbors in $R$.
\begin{enumerate}
\item If $j_z=2$ and $h_z\ge3$, transfer at $z$ using two active neighbors.
\item If $j_z=1$ and $h_z\ge5$, do the same.
\item Suppose $j_z=1$, $h_z=4$, and the edge at $z$ is a triple containing no degree-one vertex
of $J$ with $h=0$. If all four neighbors are active, pair them arbitrarily and make both
transfers at $z$ as one operation. The endpoints of the second transfer are untouched by the
first. Otherwise use two active neighbors for a single transfer.
\end{enumerate}
This procedure terminates since $r$ decreases. Hereafter degrees refer to $J$ unless indicated
otherwise. At termination we have
\begin{equation}\label{eq:local}
\begin{array}{c|l}
\text{vertex in }J & \text{condition in }R\\ \hline
\text{degree two}& h\ge1\\
\text{degree one on a pair}&h\ge3\\
\text{degree one on a triple}&h\ge3,\ \text{or }h=2\text{ with an inactive neighbor},\ \text{or }h=0 .
\end{array}
\end{equation}
These properties hold initially by Lemma~\ref{lem:slack}, and we check that each operation
preserves them. The first rule leaves at least one edge at $z$ and the second leaves at least
three. The third rule either leaves an inactive neighbor or uses all four edges. An edge to an inactive
neighbor cannot be used in a later transfer, since all three vertices of a transfer are active.
A degree-one endpoint has $h\ne0$ and hence $h\ge2$ before the transfer by induction. It has
$h\ge1$ on becoming degree two. A degree-two endpoint becomes inactive. A degree-one vertex with
$h=0$ can never change again, and there is at most one such
vertex on each triple. These observations prove~\eqref{eq:local} by induction.

At a vertex still of degree one, $h$ has changed only by even amounts. In particular, if $s=0$,
every degree-one vertex on a pair still has $h=4$, by Lemma~\ref{lem:slack} and the second rule.

A cycle of $J$ is a simple cycle in the incidence graph, with length measured by the number of
hyperedges used. The incidence graph has one node for each vertex and each hyperedge, with
adjacency given by membership. Keep all transferred pairs fixed and regroup the selected
positions within each row, preserving the edge sizes there, to minimize the number of components
of $J$. By Lemma~\ref{lem:slack}, each remaining degree-one vertex belongs to a tight row with
just one edge. Hence regrouping preserves~\eqref{eq:local} and the restriction on triples, as
well as the stopping conditions.

We will use the following consequence when counting prescriptions.
\begin{lemma}\label{lem:row}
If a pair from a row lies on a cycle of $J$, every edge from that row lies in the same
component.
\end{lemma}
\begin{proof}
Otherwise exchange an endpoint of the pair with a vertex of a same-row edge in another
component. In the incidence graph deleting the first incidence does not disconnect its
component, since the incidence lies on a cycle. The two exchanged vertices are distinct from all
other vertices in their row, so the new edges have the required sizes. Deleting the second
incidence leaves at most two pieces. The two new incidences attach all these pieces to the first component, contradicting
minimality.
\end{proof}

\section{Signing the components}\label{sec:components}
We first work with the formal choices on $J$. In each component we will specify a set of
retained edges depending only on the structure. For $x\in\Xo$ write the residue at $x$ minus
$\alpha$ in the form
\begin{equation}\label{eq:values}
       u_x+\sum_{\substack{e\ni x\\e\text{ retained in }J}}\xi_{e,x}.
\end{equation}
For a retained pair the two $\xi$'s are $1,-1$ in either order. For a retained triple they are
$0,1,-1$ in any order. The \emph{initial value} $u_x$ includes the weight minus $\alpha$, all
contributions outside the retained choices, and the means of the retained pairs at $x$. In a
transfer the contribution at the middle vertex is fixed. Exchanges still available in $R$ can
change the $u_x$.

Our assertions in this section hold for \emph{every} vector $u$ satisfying the stated
conditions. Section~\ref{sec:finish} checks the count in Lemma~\ref{lem:realize} before using
any of the choices.

\subsection{Cycles and extensions}
\begin{lemma}[Signing a cycle]\label{lem:cycle}
The pairs of an even cycle can be signed for any initial values so that every final value is
nonzero. The same holds on an odd cycle if at least one initial value is nonzero.
\end{lemma}
\begin{proof}
Two parallel pairs count as an even cycle. If a vertex has nonzero value, cancel it with one
incident pair and credit the opposite sign to the other endpoint. Delete this pair and process
the resulting path toward the vertex now at zero. At each step one of the two signs makes the
current vertex nonzero. The last vertex receives just one nonzero sign. If all initial values
are zero on an even cycle, give the vertices alternately two positive and two negative signs.
\end{proof}

To extend from a connected starting part, retain an edge meeting both reached and unreached
vertices, and add all its new vertices. Repeat until all vertices have been reached. Given the
initial values, process the extension edges in reverse order. At each step the new vertices of
that edge meet no earlier edge in the construction, so this is the last opportunity to affect
them. A pair has one new vertex. A triple has at most two, each forbidding just one residue, so
they can be given distinct allowed residues. Fill the remaining positions arbitrarily with the
remaining residues. Only the starting part remains to be completed.

Write $v$ and $v_0$ for the orders of the component and the starting part, and $p'$ and $p_0$
for their respective numbers of retained pairs. An extension pair adds one vertex. If $n_e$
counts the new vertices of an extension triple $e$, it follows that
\begin{equation}\label{eq:count}
                 v-p'=v_0-p_0+\sum_{e\text{ an extension triple}}n_e .
\end{equation}

If there is an even cycle of pairs, start from it and use Lemma~\ref{lem:cycle}. If some cycle
uses a triple, take a shortest cycle using a triple. Every triple on it has its third vertex off
the cycle. Otherwise a chord of the incidence cycle gives a shorter cycle through that triple.
Include all the third vertices in the starting part, allowing the same vertex to occur in
several triples.

After processing the extension, leave one free third position for each distinct third vertex and
assign residues arbitrarily to its other third positions. Its free position has two choices that
keep its value nonzero. When a third position receives $a$, the two cycle positions receive
$a+1,a-1$ in either order. Credit $a$ to both cycle vertices. For the last free third position
at least one of its two choices leaves the cycle values not all zero, since changing the choice
changes both incident cycle values. Lemma~\ref{lem:cycle} now applies even on an odd cycle. In
either construction $p'\le v$ by~\eqref{eq:count}, and no exchange in $R$ is needed.

\subsection{Ends of the remaining components}
In every other component, replace each triple by a new node joined to its three vertices,
keeping pairs as ordinary edges. Every edge at a new node is a bridge, since otherwise a cycle
would use a triple. All cycles are odd. Moreover, a cycle $C$ admits no path between two
distinct vertices of $C$ with edges and internal vertices outside $C$. Such a path and the two
arcs of $C$ would give three internally disjoint paths, two of the same parity, and hence an
even cycle. In particular, distinct cycles meet in at most one vertex.

If the component consists of one odd cycle, choose three of its vertices as candidates. A single
triple will also be treated separately. In any other component we choose two disjoint sets of
vertices, called \emph{ends}, as in Table~\ref{tab:ends}. At a vertex with $h=0$ no exchange in
$R$ can change the initial value.

\begin{table}[ht]
\centering\small
\caption{Ends in a component of $J$. It suffices to meet one of the indicated conditions.}
\label{tab:ends}
\begin{tabular}{@{}c@{\quad}p{.49\linewidth}@{\quad}p{.37\linewidth}@{}}
\toprule
Type&Vertices at the end&Sufficient condition on initial values\\ \midrule
A&A degree-one vertex on a pair&Its value is zero.\\[3pt]
B&Two degree-two noncut vertices on one odd cycle&One has nonzero value.\\[3pt]
C&Two degree-one vertices on one triple, both with $h>0$&Their values differ.\\[3pt]
D&Two degree-one vertices on one triple, one with $h=0$&The two values differ.\\
\bottomrule
\end{tabular}
\end{table}

To find the ends, replace the edges of each odd cycle by a star with a new node joined to all
its vertices. The resulting graph is a tree. A cycle through a new cycle node would, upon
expanding the other stars, give a walk avoiding the edges of the corresponding odd cycle between
two of its vertices. This walk contains a forbidden path between consecutive distinct visits to
that cycle. Only original vertices can be leaves. Delete its leaves once. If at least two nodes
remain, choose two leaves of the remaining tree. An original vertex that has become a leaf lost
a neighbor along a pair, giving an A end at that neighbor. A cycle node or triple node that has
become a leaf lost at least two original leaves, giving a B, C or D end. In the cycle case the
lost vertices are noncut vertices. The ends are disjoint since each deleted leaf had only one
neighbor. If one node remains, it represents a single cycle or triple, or is an original vertex
giving two A ends. A tree consisting of a single pair gives its two ends directly.

Each condition in Table~\ref{tab:ends} can be used to complete the component. Choose the
starting part according to the end selected, even if other ends might also work. For A, start at
the indicated vertex. Its initial value is zero and either signing of its only pair makes it
nonzero. For B, start with the odd cycle. The
indicated noncut vertex receives no outside contribution from the extension, so
Lemma~\ref{lem:cycle} applies. For C or D, start with the triple. The two indicated vertices
receive no contributions from the extension, so they still forbid different residues. Each of
the three lists of allowed residues has size two and their
union is $\F$. If two lists coincide, give the third vertex the missing residue and split the
common list between the other two. Otherwise cyclically permute the three forbidden residues.
For a single triple it suffices that two values differ, and for a single odd cycle that one
value is nonzero.

For A and B, formula~\eqref{eq:count} gives $p'\le v-1$ and $p'\le v$, respectively. Both bounds
decrease by at least two if the component contains a triple. Indeed, the extension must cross
such a triple, and its three incidences are bridges, so this step adds two vertices. For C and D
we start with three vertices and no pairs, giving $p'\le v-3$. The same B and C bounds apply to
a single odd cycle and a single triple, respectively.

In particular, when $X$ is independent, Lemma~\ref{lem:slack} gives minimum degree at least
three in $J$. No component can have an end or consist of a single odd cycle or triple. Thus the
cycle constructions alone suffice in this case.

\section{Choosing and ordering the representatives}\label{sec:orders}
For each component still needing an end, we want one condition in Table~\ref{tab:ends} to hold.
Two exchanges suffice to prescribe a value at A. One exchange suffices to avoid a value at B or
D. At C we first record one value and then use an exchange at the other vertex to make the two
values different. We need an order in which later exchanges preserve the earlier conditions.

The next lemma is proved in Appendix~\ref{app:order}. Its weights $\omega$ are unrelated to the
given weights $w$.

\begin{lemma}[Ordered selection]\label{lem:order}
Let $R$ be a finite simple graph. Partition a set of candidate vertices into groups $P$ with
positive integer quotas $d(P)$. Give each candidate $v$ a type with demand $d(v)$ and weight
$\omega(v)$ as follows.
\[
\begin{array}{c|ccc}
\text{type}&\text{minimum degree in }R&d(v)&\omega(v)\\ \hline
\mathrm{I}   &3&2&1/2\\
\mathrm{II}  &1&1&1/3\\
\mathrm{III} &3&1&3/4
\end{array}
\]
If $v$ has at least $d(v)$ neighbors outside the candidate set, we may waive the degree bound
and use any weight in $[0,1]$. Define $\delta_P=(d(P)-\sum_{v\in P}\omega(v))^+$. If
\begin{equation}\label{eq:quota}
                         \sum_P\delta_P<1,
\end{equation}
one can choose exactly $d(P)$ vertices per group and order the chosen vertices
$z_1,\ldots,z_\ell$ so that
\[
       |N_R(z_i)\setminus\{z_1,\ldots,z_i\}|\ge d(z_i)
       \qquad (1\le i\le\ell).
\]
\end{lemma}

The strict inequality in~\eqref{eq:quota} is sharp. Take the four vertices of $K_4$ as a
single group of type I with quota three. The deficit is $3-4/2=1$, and the third vertex
in any proposed order has only one neighbor outside its prefix.

\subsection{Groups and quotas}
Form one group for each component needing an end. For two ends take their union, excluding the
vertex with $h=0$ at D. For a single odd cycle take the three candidates specified earlier. For
a single triple take all vertices with $h>0$. Use type I for A, type II for B and type III for C
and D. For a single cycle use B, and for a single triple use C or D according as all $h>0$ or
one $h=0$.

The degree requirements follow from~\eqref{eq:local}. A candidate at C or D with $h=2$ has an
inactive neighbor, hence a noncandidate neighbor, so we may still assign weight $3/4$. The
following table specifies the quota and the vertices to keep after applying
Lemma~\ref{lem:order}.

\begin{center}\small
\begin{tabular}{@{}p{.38\linewidth}cp{.46\linewidth}@{}}
\toprule
Group&Quota&Choice to keep\\ \midrule
Two ends, neither C&1&The chosen vertex.\\
One C and one other end&2&One chosen vertex of the other end if possible, both C vertices otherwise.\\
Two C ends&3&Both vertices of one fully represented end.\\
Three vertices of an odd cycle&1&The chosen vertex, as in B.\\
Single triple, all $h>0$&2&The two chosen vertices, as in C.\\
Single triple, one $h=0$&1&The chosen vertex only, as in D.\\
\bottomrule
\end{tabular}
\end{center}

The total weights at A, B, C and D are $1/2,2/3,3/2,3/4$, respectively. Hence each group meets
its quota in weight before any candidates are omitted. Whenever we omit a candidate, we keep the
group quota and leave the vertex in $R$. The quotas guarantee the indicated choices. For
example, among three vertices of two C ends, both vertices of at least one end occur. Deleting surplus choices
preserves the order condition. We call the remaining chosen vertices \emph{representatives}. In
particular, a selected C end has two representatives and a D end has one. The vertex with $h=0$
at D supplies a fixed comparison value and never enters the order.

\subsection{Allocating disjoint exchanges}
Let $z_1,\ldots,z_\ell$ be the resulting order and $c_i$ the number of exchanges needed at
$z_i$. For A set $c_i=2$ and for B or D set $c_i=1$. Of the two representatives at a C end, give
the first $c_i=0$ and the second $c_i=1$. Both retain demand one in Lemma~\ref{lem:order}, so
the exchange counts can be assigned after the order is fixed. Let $S_0=\varnothing$, $S_i=\{z_1,\ldots,z_i\}$ and
let $H_i$ count the edges of $R$ meeting $S_i$.

\begin{lemma}[Allocating exchanges]\label{lem:prefix}
Suppose the order condition of Lemma~\ref{lem:order} holds and, for all $i$ with $c_i>0$,
\begin{equation}\label{eq:prefix}
                         H_i+c_i+2\sum_{j>i}c_j\le r .
\end{equation}
Then one can allocate disjoint pairs of edges of $R$, with $c_i$ pairs for $z_i$, so that all
the chosen end conditions can be met whenever the two labels of each pair differ modulo three.
\end{lemma}

\begin{proof}
Allocate pairs in reverse order, skipping indices with $c_i=0$. At $z_i$ choose $c_i$ edges to
vertices outside $S_i$. There are enough since $d(z_i)\ge c_i$. Both edges of a pair already
allocated at $z_j$, $j>i$, miss $S_{j-1}\supseteq S_i$, so all edges at $z_i$ are available.
Among the $r-H_i$ edges missing $S_i$ exactly $2\sum_{j>i}c_j$ have been used.
By~\eqref{eq:prefix} we can take $c_i$ of the others as partners, one for each chosen edge.

Now decide the swaps in forward order. Each pair has exactly one edge at $z_i$ and neither edge
meets $S_{i-1}$. Thus it gives two choices at $z_i$ without affecting an earlier representative.
At A the sum of two two-element subsets of $\F$ is $\F$, since each such set meets every
translate of the negative of the other. We can therefore attain zero. At B we avoid zero, and at
D we avoid the value of the vertex with $h=0$. At C the first representative stays in every
subsequent prefix despite using no pair. Record its value upon reaching it and avoid that value
at the second representative.
\end{proof}

\section{Verifying the prefix inequalities}\label{sec:prefix}
With the notation of~\eqref{eq:notation}, put $K_P=\sum_{x\in V(P)}k_x$ for a component $P$ of
$J$. A degree-one vertex contributes two and a degree-two vertex contributes one. Thus each A or
B end contributes two to $K_P$, and each C or D end contributes four. A single odd cycle
contributes at least three and a single triple contributes six.

\begin{proposition}\label{prop:order}
After at most one further transfer, the ends and representatives can be chosen and the
representatives ordered so that the order condition and~\eqref{eq:prefix} both hold.
\end{proposition}
\begin{proof}
If there are no groups, take the empty order. Otherwise, we first handle large degrees in $R$ by
placing the corresponding representatives last. For all earlier prefixes we use $r=K+s$.

\step{Late representatives}
Call a candidate \emph{late} if it meets the corresponding bound below.
\[
 \begin{array}{c|cccc}
  \text{end}&\mathrm A&\mathrm B&\mathrm C&\mathrm D\\ \hline
  \text{condition}&h\ge5&h\ge3&h\ge4&h\ge5
 \end{array}
\]
A triple giving a C end cannot have a third vertex of degree one with $h=0$, since it would then
be a single triple treated as D. Thus every late candidate has at most one active neighbor in
$R$ by the stopping rules of Section~\ref{sub:regroup}.

If there is a late candidate, omit one such candidate before applying Lemma~\ref{lem:order}.
This increases the total deficit in~\eqref{eq:quota} by at most $3/4$. Keep the representatives as in
Section~\ref{sec:orders} and move all late representatives to the end of the order. The earlier
representatives can only gain available neighbors, and each moved vertex has enough inactive
neighbors, all of which are noncandidates. Recompute $c_i$ for C ends after this move.

Consider a prefix ending at a late representative $z_i$. Among the $r-H_i$ edges missing $S_i$
there are at least two from the omitted late candidate to inactive vertices. There are also at
least $2c_j$ such edges from each subsequent representative $z_j$. These edges are distinct
because their active endpoints are distinct. Since $c_i\le2$, this proves~\eqref{eq:prefix} for
these prefixes.

\step{The other prefixes}
For a prefix preceding the late part let $C_i(P)$ be the contribution of component $P$ to
\[
          \sum_{j\le i} h_{z_j}+2\sum_{j>i}c_j.
\]
Call it the cost of $P$ at $i$ and set it to zero if $P$ has no representative. Counting the
edges internal to $S_i$ just once in $H_i$ gives
\begin{equation}\label{eq:cost}
 r-H_i-2\sum_{j>i}c_j
     =s+|E(R[S_i])|+\sum_P\bigl(K_P-C_i(P)\bigr).
\end{equation}
We need the right side to be at least $c_i$. All its terms are nonnegative by the following
bounds.
\[
\begin{array}{c|cccc}
\text{chosen end}&\mathrm A&\mathrm B&\mathrm C&\mathrm D\\ \hline
\text{upper bound on }C_i(P)&4&2&6&4\\
\text{lower bound on }K_P&4&3&6&6
\end{array}
\]
Indeed, the representatives in the prefix are nonlate. At C the cost is at most six if both
representatives are in the prefix, at most $3+2$ if only the first is, and two otherwise. The
other columns follow directly from the thresholds and the contributions to $K_P$. Since
$c_i\le2$, we are done for $s\ge2$. Suppose $s\le1$.

\step{A triple with a degree-one vertex}
Fix one component $P$ containing such a triple. If it needs no representative, it contributes at
least two to the last sum of~\eqref{eq:cost}. If both specified ends are of types A or B, the
vertex on the triple contributes two to $K_P$ in addition to those ends. If there is a C or D
end, or if $P$ is a single triple, then $K_P\ge6$. Thus $K_P-C_i(P)\ge2$ unless $P$ uses C.

Suppose $P$ uses C. If $s=0$, its degree-one representatives originally had $h=4$. Since $h$ has
changed by even amounts, a nonlate one must have $h=2$. Hence $C_i(P)\le4$, even when the two
representatives lie on opposite sides of the prefix.

If $s=1$, only an index of type A needs one additional unit. In the nonlate part take the
longest initial segment inducing no edge of $R$. Within this segment place all C representatives
last, preserving the relative order within both classes. The order condition persists because
the segment is independent and all subsequent prefix sets are unchanged. Recompute the exchange
counts. An A prefix ending in this segment contains no C representative, so $C_i(P)=2$. Every
longer nonlate prefix induces an edge, supplying the necessary unit in~\eqref{eq:cost}.

\step{Only A and B ends}
We may now assume that no triple contains a degree-one vertex. If any group has one A and one B
end, fix \emph{one} such group $P$. Restart with the full candidate sets and delete only its A
candidate to force the use of B in $P$. The deficit is $1-2/3=1/3$. Omitting one late candidate
among those remaining, if any, adds at most $1/2$, so the total is still below one. Repeat the
selection and the argument for late representatives. For every earlier prefix we have
$K_P-C_i(P)\ge4-2=2$, as required.

There remain $a$ groups with two A ends, called AA groups, and $c$ groups with only B
candidates, including single odd cycles. If $a=0$, each group saves at least one, enough since
now $c_i\le1$. Suppose $a>0$. For every early prefix we have $H_i+2\sum_{j>i}c_j\le4a+2c$, so
$r\ge4a+2c+2$ would suffice.
Since $r\ge K\ge4a+3c$, only the following cases remain.
\begin{equation}\label{eq:small}
\begin{array}{ll}
 c=0,&r=4a\ \text{or}\ 4a+1,\\
 c=1,&r=4a+3,\quad K=r,\quad s=0.
\end{array}
\end{equation}

\step{The critical cases}
Restore all candidates and discard the provisional order. Let $T_0$ consist of the $2a$
candidates of the AA groups. Put $L=\sum_{x\in\Xo\setminus T_0}h_x$ and $t_3=|\{x\in
T_0:h_x=3\}|$. As $h_x\ge3$ on $T_0$, the degree sum gives
\begin{equation}\label{eq:outside}
       L+\sum_{x\in T_0}(h_x-4)^+=2(r-4a)+t_3.
\end{equation}

If $c=0$, then $t_3\le2$ by Lemma~\ref{lem:slack} and preservation of parity at degree-one
vertices. Thus the right side of~\eqref{eq:outside} is at most four. A candidate in $T_0$ with
$h\ge5$ would have at least four distinct inactive neighbors outside $T_0$, giving $L\ge4$ and a
positive term in the sum on the left. Hence $h\le4$ throughout $T_0$.

If $c=1$, we have $s=0$ and $h=4$ throughout $T_0$, so $L=6$. The B group is a
single triangle, since $K_P=3$ and two B ends would contribute four. Its three candidates
are active with $h\ge1$. If one had $h\ge3$, it would also have two distinct inactive
neighbors. Together with the two other candidates this gives $L\ge3+2+2=7$, a contradiction.
Hence all B candidates have $h\le2$.

Suppose first that $a=1$. For $c=0$, the two A candidates meet at least $3+3-1=5$ distinct edges
of $R$. Thus $r=5$ and both have $h=3$. Either one alone satisfies~\eqref{eq:prefix}. For $c=1$,
they meet at least $4+4-1=7=r$ edges. Choose a B candidate and then an adjacent A candidate,
which exists since every edge meets $T_0$. The A candidate still has at least three neighbors
outside the prefix. We have $H_1\le2$ and $H_2\le2+4-1=5$, so the two left sides
of~\eqref{eq:prefix} are at most $2+1+4=7$ and $5+2=7$, respectively.

\step{One further transfer}
Let $a\ge2$. The difficulty is already visible when $c=0$ and $r=4a$. The first representative
would have $H_1\ge3$ and hence $H_1+2+4(a-1)>r$.

Some $u\in T_0$ has two neighbors $x,y\in T_0$ belonging to different AA groups. Otherwise every vertex of
$T_0$ has at most two neighbors in $T_0$. For $c=0$ at least $4a-2>4$ edges then leave $T_0$,
since at most two of its vertices have $h=3$ and the others have $h=4$. For $c=1$ at least
$4a>6$ leave it. Both conclusions contradict the corresponding bound on $L$.

Transfer at $u$ using $ux,uy$. The pair $xy$ joins two components by a bridge. The other A
candidate of each of these groups retains degree one in $J$. Either can start the extension in
the joined component. Together they give one AA group in place of the two old groups.

Of the candidates in the new groups, only $u$ has lost degree in $R$. Omit it from selection.
Whether it belongs to the merged group or to a third AA group, its partner is still available.
Thus no degree bound at $u$ is needed, and the deficit is $1/2$. Apply
Lemma~\ref{lem:order} afresh. All chosen A and B vertices have $h\le4$ and $h\le2$,
respectively. With $r$ denoting the count before this transfer, every new prefix therefore
satisfies
\[
     H_i+c_i+2\sum_{j>i}c_j\le4(a-1)+2c+2\le r-2,
\]
where the last inequality follows from~\eqref{eq:small}. This is~\eqref{eq:prefix} in the new
graph.
\end{proof}

\section{Completing the labeling}\label{sec:finish}
\begin{proof}[Proof of Theorem~\ref{thm:main}]
The empty graph is immediate. Otherwise fix the partition and matching of Lemma~\ref{lem:leaf}
and construct $J,R$ as in Section~\ref{sec:degrees}. Proposition~\ref{prop:order} selects the
ends and orders the representatives. Lemma~\ref{lem:prefix} allocates their pairs of edges in
$R$. In each component of $J$ choose the starting part and extension edges of
Section~\ref{sec:components} for the selected end, or for a cycle if no end is needed. These structural choices determine which edges to retain before
any initial values in~\eqref{eq:values} are known.

To apply Lemma~\ref{lem:realize}, count one prescription for each retained pair and each
allocated exchange. A component of order $v$ with no representative costs at most $v$
by~\eqref{eq:count}. A component containing a triple and needing an end uses at most $v-2$
retained pairs by Section~\ref{sec:components}, and at most two allocated exchanges. Two cases
remain, each with a possible excess of one.

Consider a component without a triple. At A we have at most $v-1$ retained pairs and two
exchanges. The only pair incident with the chosen degree-one vertex is retained. By
Lemma~\ref{lem:slack} it comes from a tight row. This row must be matched, since an unmatched tight row gives a triple.
This pair supplies the controls and saves one prescription.

At B we have at most $v$ retained pairs and one exchange. The chosen noncut vertex of the
starting cycle has degree two. It has at least one original row incidence by
Lemma~\ref{lem:slack}, since transfers only add pairs and regrouping preserves the number of row
incidences. Thus at least one of its cycle pairs is a retained row pair. By Lemma~\ref{lem:row},
all pairs and triples from this row lie in the same component. This remains true after the
possible final transfer of Proposition~\ref{prop:order}, which joins components by a bridge and
creates no new cycle. The row cannot be unmatched and odd, since that would put a triple in the
component. Hence this row also saves a prescription. In both A and B the saving belongs to this
component alone.

Summing gives at most $|\Xo|\le b$ prescriptions. Apply Lemma~\ref{lem:realize}, including the
assignment of roles in every unmatched even row. Freeze the actual contributions of all
unretained edges of $J$. Their labels need not differ modulo three. For retained pairs credit
the means at their endpoints. At the middle vertex of each retained transfer include $2\gamma$, the sum of the two residues. This determines~\eqref{eq:values} with the current order of the labels on $R$.

First set the initial values required by the chosen ends, using the allocated exchanges in the
order of Lemma~\ref{lem:prefix}. Then complete the components as in
Section~\ref{sec:components}. All centers in $\Xo$ now avoid $\alpha$. No operation changes the
matched-leaf residues, and in the exceptional case $p$ avoids both leaf residues by
Lemma~\ref{lem:leaf}.

The terminal edges and the signs of the controls are now fixed. Lemma~\ref{lem:finish} assigns
the remaining labels and distinguishes all weighted sums. The reduction in the introduction
gives the assertion for real weights.
\end{proof}

\clearpage
\appendix
\section{Proof of the ordered selection lemma}\label{app:order}
We prove Lemma~\ref{lem:order} using the homological form of Hall's theorem due to
Meshulam~\cite{Meshulam01,Meshulam}. The main step is the weighted bound~\eqref{eq:eta}. We give
the chain arguments for both the bound and its application to the quotas.

\subsection{Obstructions and chains}
We may assume the candidate set $V_0$ is nonempty. A nonempty $F\subseteq V_0$ is an \emph{obstruction} if
\[
                  |N_R(v)\setminus F|<d(v)\quad(v\in F).
\]
All neighborhoods are taken in the original graph $R$, even when we restrict the candidate set.
A chosen set admits the order of Lemma~\ref{lem:order} exactly when it contains no obstruction.
Indeed, the last vertex of an obstruction would violate the order condition. Conversely, in a
set with no obstruction we can choose a last vertex with enough outside neighbors, remove it and
repeat.

A minimal obstruction induces a connected graph, since otherwise each component would be an
obstruction. A candidate with at least $d(v)$ noncandidate neighbors lies in no obstruction. For
the remaining candidates the table in Lemma~\ref{lem:order} yields
\begin{equation}\label{eq:inside}
\begin{array}{c|ccc}
\text{type of }v\in F&\mathrm I&\mathrm{II}&\mathrm{III}\\ \hline
\text{minimum number of neighbors in }F &2&1&3\\
\text{maximum number outside }F &1&0&0
\end{array}
\end{equation}

For each subset $W$ of the candidates let $\K(W)$ consist of all subsets of $W$ containing no
obstruction. This is a simplicial complex, that is, a family of sets closed under taking
subsets. We use augmented simplicial chains over $\mathbb F_2$. An $i$-chain is a formal sum of
faces of size $i+1$. The empty face generates degree $-1$ and has boundary zero. The boundary
$\partial$ of any other face is the sum of the faces obtained by deleting one vertex. Then
$\partial^2=0$, since two vertices can be deleted in either order. A cycle is a chain with zero
boundary. An $i$-cycle \emph{bounds} if it is the boundary of an $(i+1)$-chain. For a complex
$L$, let $\eta(L)$ be the least $i+1$ for which some $i$-cycle is not a boundary, with value
$\infty$ if no such $i$ exists. We prove
\begin{equation}\label{eq:eta}
                      \eta(\K(W))\ge\sum_{v\in W}\omega(v).
\end{equation}

\subsection{A deletion recurrence}
Fix $W\subseteq V_0$. Start with the hypergraph $\HH$ on $W$ whose edges are the minimal
obstructions contained in $W$. For any current hypergraph write $K(\HH)$ for the complex of sets
containing none of its edges and $\eta(\HH)=\eta(K(\HH))$.

Each edge has a \emph{record}, initially the edge itself. When vertices are removed, every
surviving edge inherits its record and equals the intersection of that record with the current
ground set. Discard strict supersets of other edges and keep just one copy of each repeated
edge, with one of its records. Discarded records never return. If a singleton occurs, remove its
vertex and discard all edges containing it. These simplifications leave the family of allowed
faces unchanged.

If edges remain and none is a singleton, choose an edge $E$ of size $s\ge2$. Give priority to an
edge containing a current vertex of type II. If there is none, choose an edge whose
\emph{record} has maximum size. Delete $E$ alone to form $\HH'$. To form $\HH''$, also remove
the vertices of $E$ from the ground set and from all remaining edges. No empty edge arises
because no other current edge is contained in $E$. We claim
\begin{equation}\label{eq:rec}
              \eta(\HH)\ge\min\{\eta(\HH'),\,\eta(\HH'')+s-1\}.
\end{equation}

For disjoint faces write $A*B=A\cup B$ and extend bilinearly to chains on disjoint vertex sets.
Over $\mathbb F_2$,
$\partial(A*B)=(\partial A)*B+A*(\partial B)$.
Take an $i$-cycle $z$ in $K(\HH)$ with $i+1$ below the right side of~\eqref{eq:rec}. It has a
filling $b$ in $K(\HH')$. A face of $K(\HH')$ containing $E$ is precisely $E\cup\tau$ with
$\tau\in K(\HH'')$. Split the filling as
\[
       b=b_0+E*u,\qquad b_0\in \mathcal C_{i+1}(K(\HH)),\qquad
             u\in \mathcal C_{i+1-s}(K(\HH'')),
\]
where $\mathcal C_j$ denotes the space of $j$-chains, taken to be zero for $j<-1$. Since
$\partial b=z$ has no face containing $E$, we have $\partial u=0$. The inequality
$i+2-s<\eta(\HH'')$ gives $u=\partial v$. Now
\[
         b+\partial(E*v)=b_0+(\partial E)*v
\]
is a filling of $z$ in $K(\HH)$, since all its faces lie in $K(\HH')$ and none contains $E$. This includes $\tau=\varnothing$ and
proves~\eqref{eq:rec}.

With no edges left, $\eta=0$ on the empty ground set and $\eta=\infty$ otherwise. In the latter
case, adjoining one fixed vertex to faces missing it and sending other faces to zero gives an
operator $L$ with $\partial L+L\partial=1$. Each step removes at least one edge. Thus
iterating~\eqref{eq:rec} bounds $\eta$ below by the minimum cost of a path ending with empty
ground set, with minimum $\infty$ if there is no such path.

Write $C_j$ for the successive sets of removed vertices on a path and $F_j$ for their records,
including singleton removals. The cost is $\sum_j(|C_j|-1)$, since deleting an edge alone costs
zero. On a path ending with empty ground set, every surviving vertex at every stage belongs to a
current edge. Otherwise it could never be removed. In particular all vertices on such a path
satisfy the original degree and weight conditions in the table of Lemma~\ref{lem:order}.

\subsection{Charging the removed sets}
Fix a path ending with empty ground set. We compare the cost $|C_j|-1$ with the weight of $C_j$.
For every $v\in C_j$ draw an arc $u\to v$ whenever $u\in F_j\setminus C_j$ and $uv\in E(R)$.
Give this arc weight $4/3$ if $v$ has type II and weight one otherwise. Every arc points from an
earlier removed vertex to a later one. Write $a_j$ and $b_j$ for the total weights of arcs
leaving and entering $C_j$.

Let $p,q,l$ count the vertices of types I, II and III in $C_j$, respectively, and put $t=p+q+l$.
We claim
\begin{equation}\label{eq:arcs}
   a_j-b_j\le 2p+\tfrac83q+l-4
       =4(t-1)-4\sum_{v\in C_j}\omega(v).
\end{equation}
At the removal of $C_j$ all later vertices are outside $F_j$, since $C_j$ is its intersection
with the current ground set. By~\eqref{eq:inside} only type I vertices can send arcs, each at
most one. Indeed, a later neighbor is removed just once and has only one record at removal.

\step{Singletons}
A singleton sends no arc, since no record containing its vertex survives. All its neighbors in
its record were removed earlier. Thus $b_j$ is at least $2,4/3,3$ for types I, II and III,
respectively. These are exactly the incoming weights required in~\eqref{eq:arcs}.

\step{Nonsingletons containing type II}
Here $a_j\le4p/3$. It suffices that
\[
                    \tfrac23p+\tfrac83q+l+b_j\ge4.
\]
For $t\ge3$ or $q\ge2$ the first three terms suffice. When $t=2$ and $q=1$, the other vertex
needs at least two neighbors in $F_j$ and has at most one in $C_j$. Hence $b_j\ge1$, which
suffices.

\step{Nonsingletons without type II}
By the priority rule, no current edge contains a type II vertex. Since every surviving vertex
belongs to a current edge, no later vertex has type II. Hence $a_j\le p$, and $b_j\ge4-t$
suffices. This is automatic for $t\ge4$. If $t=2$, both vertices have an earlier neighbor in the
record and $b_j\ge2$. If $t=3$ and $C_j\ne F_j$, the connected graph $R[F_j]$ has an edge
between $C_j$ and $F_j\setminus C_j$, giving $b_j\ge1$.

It remains to handle $T=C_j=F_j$ with $|T|=3$. By~\eqref{eq:inside}, $T$ induces a triangle of
type I vertices, each of degree exactly three in $R$. Since $F_j$ was a largest current record
and no new records are created, all later records have size at most three. In particular all
later vertices have type I.

If $u\in T$ sends an arc to $v\in C_k$, then $u\in F_k$ has at least two neighbors in $F_k$ and
only one outside $T$. Thus $F_k$ consists of $v$ and two vertices of $T$. As $v$ also has at
least two neighbors in $F_k$, it receives exactly two arcs from $T$. Each recipient is removed
only once. The number of outgoing arcs is therefore even and at most three. Hence $a_j\le2$, as
required.

Summing~\eqref{eq:arcs} cancels all arc weights. The $C_j$ partition $W$, so every path under
consideration has cost at least $\sum_{v\in W}\omega(v)$. This proves~\eqref{eq:eta}.

\subsection{From the bound to the quotas}
Give each original candidate its own color. For each group $P$ of size $m$ and quota $d$ we have
$m\ge d$ by~\eqref{eq:quota} and $\omega\le1$. Add $m-d$ disjoint auxiliary sets for this group,
each containing one new vertex of every color of $P$. All auxiliary sets are disjoint. An
allowed face consists of an obstruction-free set of original vertices together with at most one
vertex from each auxiliary set. In a face with one vertex of every color, at least $d$ of the
$m$ colors of $P$ must then be represented by original candidates.

For a set $I$ of colors let $W_I$ be the original candidates of these colors and $L_I$ the
complex of allowed faces using only these colors. Starting from $\K(W_I)$, each auxiliary set of
a group represented in $I$ adds a nonempty set of new vertices, at most one of which may be
adjoined to any old face. This increases $\eta$ by at least one. Indeed, for an old complex $K$,
write a cycle of dimension $0\le i<\eta(K)$ in the enlarged complex as $u+\sum_v v*u_v$ over the
new vertices $v$. Comparing terms containing $v$ in its boundary gives $\partial u_v=0$. Since
$u_v$ has dimension $i-1$, write $u_v=\partial w_v$. Adding the boundaries $\partial(v*w_v)$
leaves a cycle in $K$, which bounds after adjoining any one new vertex. Dimension $-1$ follows
from nonemptiness.

If $j=|P\cap W_I|>0$, the omitted candidates of $P$ have total weight at most $m-j$. Thus
\[
    \sum_{v\in P\cap W_I}\omega(v)+(m-d)
          \ge (d-\delta_P)-(m-j)+(m-d)=j-\delta_P.
\]
Summing over the represented groups and using~\eqref{eq:eta} yields
$\eta(L_I)\ge |I|-\sum_P\delta_P>|I|-1$. Hence $\eta(L_I)\ge|I|$.

We finish with the chain proof of the colorful simplex criterion~\cite[Proposition~2.6]{DGM}.
Take $u_\varnothing$ to be the empty face. For nonempty $I$ choose, by induction on $|I|$, an
$(|I|-1)$-chain $u_I$ in $L_I$ satisfying
\[
                       \partial u_I=\sum_{i\in I}u_{I\setminus\{i\}}.
\]
The right side is a cycle of dimension $|I|-2$ by double cancellation, with the empty face when
$|I|=1$. It bounds since $|I|-1<\eta(L_I)$.
Send a face to its set of colors, or to zero if a color repeats. The resulting linear map
commutes with $\partial$. If just one color occurs twice and all others occur once, the only two
potentially nonzero boundary terms cancel. All other repetitions give zero throughout. The empty
face maps to itself. Induction gives that $u_I$ maps to the face $I$, since the top chain space
of the simplex on nonempty $I$ has only one basis element and its boundary is nonzero. Taking
all colors gives a face with exactly one vertex of each color. By construction each quota is
met. Delete the auxiliary vertices and any excess choices. The remaining set has no obstruction
and hence admits the required order.
This proves Lemma~\ref{lem:order}.\hfill$\square$

\clearpage
\section*{Declarations}
\noindent\textit{Funding.} Kecai Deng received partial support from the Natural Science
Foundation of Fujian Province (No.~2026J001751), the Fundamental Research Funds for the Central
Universities (No.~ZQN-904), and the National Natural Science Foundation of China (No.~11701195).
Xiaowei Yu received partial support from the National Natural Science Foundation of China
(No.~12571367).

\smallskip\noindent\textit{Data availability.} This work uses no datasets.

\smallskip\noindent\textit{Conflict of interest.} The authors declare no competing interests.

\smallskip\noindent\textit{Use of generative AI.} The authors used OpenAI's ChatGPT in
developing and checking proof strategies and in preparing the manuscript. The authors take
responsibility for its mathematical content and presentation.

\end{document}